\pdfoutput=1
\documentclass[11pt,reqno]{amsart}

\usepackage{a4wide}
\usepackage{amsmath,amssymb,amsfonts,amsthm}
\usepackage{mathtools}
\usepackage{esint}
\usepackage{xcolor}
\usepackage[colorlinks=true,allcolors=.,citecolor=blue]{hyperref}
\usepackage{aliascnt}
\usepackage[nameinlink]{cleveref}

\newcommand{\R}{{\mathbb R}}
\newcommand{\PV}{\mathrm{PV}}
\newcommand{\al}{\alpha}
\newcommand{\be}{\beta}
\newcommand{\ga}{\gamma}
\newcommand{\de}{\delta}
\newcommand{\e}{\varepsilon}
\newcommand{\ze}{\zeta}
\newcommand{\la}{\lambda}
\newcommand{\si}{\sigma}
\newcommand{\vp}{\varphi}
\newcommand{\om}{\omega}
\newcommand{\La}{\Lambda}
\newcommand{\Ph}{\Phi}
\newcommand{\ti}{\times}
\newcommand{\lan}{\langle}
\newcommand{\ran}{\rangle}
\newcommand{\su}{\subset}
\newcommand{\qu}{\quad}
\newcommand{\nin}{\notin}
\newcommand{\sm}{\setminus}
\newcommand{\ra}{\rightarrow}
\newcommand{\D}{\nabla}
\newcommand{\fr}{\frac}
\newcommand{\bS}{\mathbb{S}}
\newcommand{\supp}{\operatorname{supp}}
\newcommand{\dist}{\operatorname{dist}}

\newtheorem{theorem}{Theorem}[section]
\newaliascnt{lemma}{theorem}
\newtheorem{lemma}[lemma]{Lemma}
\aliascntresetthe{lemma}
\newaliascnt{proposition}{theorem}
\newtheorem{proposition}[proposition]{Proposition}
\aliascntresetthe{proposition}
\newaliascnt{corollary}{theorem}

\aliascntresetthe{corollary}

\theoremstyle{definition}
\newaliascnt{definition}{theorem}
\newtheorem{definition}[definition]{Definition}
\aliascntresetthe{definition}
\newaliascnt{assumption}{theorem}
\newtheorem{assumption}[assumption]{Assumption}
\aliascntresetthe{assumption}
\newaliascnt{examples}{theorem}
\newtheorem{examples}[examples]{Examples}
\aliascntresetthe{examples}

\theoremstyle{remark}
\newaliascnt{remark}{theorem}
\newtheorem{remark}[remark]{Remark}
\aliascntresetthe{remark}

\crefname{assumption}{assumption}{assumptions}
\Crefname{assumption}{Assumption}{Assumptions}

\numberwithin{equation}{section}

\title[Liouville theorems with degenerate kernels]
      {Liouville theorems with degenerate kernels: from fractional $p$-diffusion to nonlocal mean curvature}

\author{Takwon Kim}
\address{School of Mathematics, Statistics and Data Science,
         Sungshin Women's University, Seoul 02844, Republic of Korea}
\email{takwon@sungshin.ac.kr}

\author{Taehun Lee}
\address{Department of Mathematics, Konkuk University,
         Seoul 05029, Republic of Korea}
\email{taehun@konkuk.ac.kr}



\begin{document}

\begin{abstract}
We study a Liouville problem for nonlocal operators of fractional $p$-Laplacian type.
We show that every nonnegative function $u$ satisfying $\mathcal L_{K,p}u\ge u^q$ weakly in $\R^n$ vanishes almost everywhere for $0<q\le \fr{n(p-1)}{n-sp}$ if $n>sp$ and for every $q>0$ if $n\le sp$.
Here the kernel $K$ is assumed to be measurable, nonnegative, and symmetric, with $K(x,y)\le \La|x-y|^{-n-sp}$.
In particular, we do not assume any lower bound for $K$ other than nonnegativity.
Our result includes anisotropic, degenerate, finite-range, and tempered kernels, as well as bounded kernels with compact support.
We also obtain a sharp Liouville theorem for the nonlocal mean curvature of entire graphs.
\end{abstract}

\maketitle

\section{Introduction}

Let $n\ge 1$, $0<s<1$, $p>1$, and $q>0$.
This paper concerns the nonexistence of nontrivial nonnegative functions $u$ satisfying the following inequality in the weak sense
\begin{align}\label{eq:intro-problem}
\mathcal L_{K,p}u \ge u^q \qu \text{in } \R^n,
\end{align}
where the operator $\mathcal L_{K,p}$ is formally given by
\begin{align}\label{eq:intro-operator}
\mathcal L_{K,p}u(x) := \PV\int_{\R^n} |u(x)-u(y)|^{p-2}(u(x)-u(y))K(x,y)\,dy.
\end{align}
Throughout the paper, we assume that $K$ is measurable and symmetric and that there exists a constant $\La>0$ such that
\begin{align}\label{eq:intro-kernel}
0 \le K(x,y) \le \La |x-y|^{-n-sp} \qu \text{for a.e. } (x,y)\in \R^{2n}.
\end{align}
We do not assume that $K$ is translation invariant.

\subsection{Background and main result}

A classical problem concerning the Lane--Emden equation $-\Delta u=u^q$ is to determine the range of $q>0$ for which the equation admits a nontrivial nonnegative supersolution in $\R^n$.
For $1<p<n$, Serrin and Zou \cite{SerrinZou02} showed that $-\Delta_p u=u^q$ admits no nontrivial nonnegative continuous weak supersolution in $\R^n$ if and only if $0<q\le \fr{n(p-1)}{n-p}$.
In the nonlocal case, Felmer and Quaas \cite{FelmerQuaas11} and Wang and Xiao \cite{WangXiao16} studied the corresponding problems for fractional Pucci extremal operators and the fractional Laplacian, respectively.
See also Jleli and Samet \cite{JleliSamet26} for $(-\Delta)^s u\ge f(u)$.

For the fractional $p$-Laplacian with $n>sp$, the exponent corresponding to $\fr{n(p-1)}{n-p}$ is given by
\begin{align}
q_S:=\fr{n(p-1)}{n-sp}.
\end{align}
For $n\ge 2$, Del Pezzo and Quaas \cite{DelPezzoQuaas26} proved the nonexistence of nontrivial nonnegative continuous viscosity supersolutions for $0<q<q_S$ and constructed positive supersolutions for $q>q_S$.
They left the case $q=q_S$ open.
Biswas and Quaas \cite{BiswasQuaas26} studied the same problem in a cone $C_\om=\{r\theta:r>0,\,\theta\in\om\}$, where $\om$ is a proper $C^2$ domain in $\bS^{n-1}$.
They obtained analogous results with a critical exponent depending on $\om$.

In the whole space, Liu \cite{Liu25_arxiv} showed that a nonnegative weak supersolution must vanish for $0<q\le q_S$ if $n>sp$ and for every $q>0$ if $n\le sp$.
This includes the critical case $q=q_S$.
Liu used a weak Harnack inequality and, in the case $n>sp$, obtained a lower bound for a nontrivial supersolution at infinity by comparing it with the fundamental solution.
For the equation $(-\Delta_p)^s u=u^q$, Wang and Xie \cite{WangXie26} proved a Liouville theorem in the full Sobolev subcritical range.

We observe that the kernels of the above nonlocal operators satisfy
\begin{align*}
K(x,y)\ge \la |x-y|^{-n-sp}
\end{align*}
for some positive constant $\la$.
Together with \eqref{eq:intro-kernel}, this condition corresponds to the uniform ellipticity of local equations.
Here we allow $K$ to vanish. A weak Harnack inequality may then fail, and in general we do not have an explicit fundamental solution.

We show that the upper bound in \eqref{eq:intro-kernel} suffices to obtain the same range of exponents as for the fractional $p$-Laplacian.

\begin{theorem}\label{thm:Liouville}
Let $n\ge 1$, $0<s<1$, $p>1$, and $q>0$, and let $K$ be a measurable, nonnegative, symmetric kernel satisfying \eqref{eq:intro-kernel}.
Suppose that $u\ge 0$ satisfies \eqref{eq:intro-problem} weakly in $\R^n$ (see \Cref{def:weaksol}).
If $n>sp$, then $u=0$ almost everywhere in $\R^n$ for $0<q\le q_S$.
If $n\le sp$, the same conclusion holds for every $q>0$.
\end{theorem}

\begin{remark}
In the case $n>sp$, the upper bound for $q$ is sharp for the fractional $p$-Laplacian, i.e., when $K(x,y)=|x-y|^{-n-sp}$.
Indeed, for each $q>q_S$, Liu \cite[Section~4]{Liu25_arxiv} showed that a positive multiple of $(1+|x|^2)^{-\be/2}$ is a pointwise supersolution for a suitable $\be>0$.
For a given kernel $K$, however, the upper bound $q_S$ need not be sharp.
For instance, if $K\equiv 0$, then $u=0$ almost everywhere for any $q>0$.
When $n>p$, we expect the finite-range and exponentially tempered kernels in \Cref{sec:framework} with $a\equiv 1$ to have the same critical exponent as the local $p$-Laplacian.
It would be interesting to determine for which kernels $q_S$ is sharp and how the optimal range of $q$ depends on the decay of $K$ at infinity.
See also Del Pezzo, Pichucho, and Quaas \cite{DelPezzoPichuchoQuaas26} for the Serrin exponent associated with sums of fractional $p_i$-Laplacians.
\end{remark}

In the case of $p=2$, Birindelli, Du, and Galise \cite{BirindelliDuGalise25} obtained a Liouville theorem for classical supersolutions of equations with conical diffusion under a growth assumption at infinity.
In \cite{KL26} we considered the inequality
\begin{align*}
\mathcal L_{K,2}u\ge |u|^q \qu \text{in } \R^n
\end{align*}
for kernels of the form $K(x,y)=k(x-y)$ satisfying \eqref{eq:intro-kernel}, where $k$ is even.
Without imposing a sign condition on $u$, we showed that every distributional solution of this inequality vanishes for $1\le q\le \fr{n}{n-2s}$ if $n>2s$ and for any $q\ge 1$ if $n\le 2s$.
For nonnegative weak supersolutions, \Cref{thm:Liouville} also covers $0<q<1$ and allows $K$ to depend on $x$ and $y$ separately.

\subsection{Method of proof}

Since $\mathcal L_{K,p}$ is nonlinear for $p\ne 2$, we cannot transfer it to the test function as in the two papers above.
Following the test function method of Mitidieri and Pokhozhaev \cite{MitidieriPohozaev01}, we use $(u+\e)^{-\al}\vp$ as a test function, where $\al,\e>0$ and $\vp$ is a nonnegative cutoff function.
In letting $\e\ra 0$, we have to deal with negative powers of $u$.

Although the strong maximum principle may fail, it follows from the discrete Picone inequality of Brasco and Franzina \cite{BrascoFranzina14} that $K(x,y)=0$ for a.e. $(x,y)\in\{u=0\}\ti\{u>0\}$ (see \Cref{lem:zero-set-decoupling}).
Thus we may restrict the double integral to $\{u>0\}\ti\{u>0\}$.

For $0<q\le p-1$, by iterating an inequality of Picone type we obtain
\begin{align*}
\lim_{R\ra\infty}\int_{\{u>0\}\cap B_R}u^{-\be}\,dx=0
\end{align*}
for some $\be\ge 0$ (see \Cref{sec:picone-branch}).
Since the integral is nondecreasing with respect to $R$, we deduce that $u=0$ almost everywhere.

For $q>p-1$, let $\vp_R$ be a cutoff function supported in $B_{2R}$ with $\vp_R=1$ on $B_R$.
We use $(u+\e)^{-\al}\vp_R$ to derive a Caccioppoli estimate (see \Cref{prop:negative-caccioppoli}) and then test \eqref{eq:intro-problem} with $\vp_R$ itself.
In both cases we need only estimate the cutoff terms for pairs $(x,y)$ satisfying
\begin{align*}
(u(x)-u(y))(\vp_R(x)-\vp_R(y))>0.
\end{align*}
By symmetry, we may assume that $\vp_R(x)>\vp_R(y)$, so that $x\in B_{2R}$ and $u(x)>u(y)$. Thus no separate estimate of $u$ outside $B_{2R}$ is needed.

Combining the two estimates and using the upper bound in \eqref{eq:intro-kernel}, we obtain
\begin{align*}
\int_{B_R}u^q\,dx\le CR^{n-\fr{spq}{q-p+1}}.
\end{align*}
If $n>sp$ and $q<q_S$, or if $n\le sp$, the right-hand side tends to zero as $R\ra\infty$.
In the critical case $q=q_S$, we only obtain $u^q\in L^1(\R^n)$.
Using this integrability, we estimate lower powers of $u$ separately on a fixed ball and its complement to conclude that $u=0$ almost everywhere.
In particular, we do not use a fundamental solution or a lower bound for $u$ at infinity.

\subsection{Application to nonlocal mean curvature}

We use $H_s[u]$ to denote the nonlocal mean curvature of the graph of $u\colon\R^n\ra \R$.
Here $0<s<1$ is the parameter in the fractional perimeter introduced by Caffarelli, Roquejoffre, and Savin \cite{CaffarelliRoquejoffreSavin10}.
Cozzi, Farina, and Lombardini \cite{CozziFarinaLombardini21} showed that if an entire graph has constant nonlocal mean curvature, then this constant is zero.
Applying their argument to a nonnegative weak supersolution of $H_s[u]=u^q$ in $\R^n$, we obtain
\begin{align*}
\int_{B_R}u^q\,dx\le CR^{n-s} \qu \text{and hence} \qu
\fr{1}{|B_R|}\int_{B_R}u^q\,dx\le CR^{-s}\ra 0 \qu \text{as } R\ra \infty.
\end{align*}
The decay of the average alone does not imply that $u=0$ almost everywhere.

For a given $u$, we can express $H_s[u]$ in terms of a symmetric kernel $K_u$ satisfying $0\le K_u(x,y)\le |x-y|^{-n-1-s}$.
Thus, \eqref{eq:intro-kernel} holds with $p=2$ and $\bar s=\fr{1+s}{2}$ in place of $s$.
Note that if the difference quotients of $u$ are unbounded, then there is no $\la>0$ such that $K_u(x,y)\ge \la |x-y|^{-n-1-s}$ for all $x\ne y$.

Since the weak formulation of $H_s[u]\ge u^q$ requires no growth condition on $u$ at infinity (see \cite[Section~2.4]{CozziLombardini21}), we cannot apply \Cref{thm:Liouville} directly.
We first verify that the test functions involving negative powers of $u+\e$ are admissible for any nonnegative weak supersolution
\begin{align*}
u\in W^{s,1}_{\mathrm{loc}}(\R^n)\cap L^q_{\mathrm{loc}}(\R^n).
\end{align*}
Arguing as in the proof of \Cref{thm:Liouville}, we obtain $u=0$ almost everywhere for any $q>0$ if $n=1$ and for $0<q\le \fr{n}{n-1-s}$ if $n\ge 2$ (see \Cref{thm:nonlocal-mean-curvature}).
In particular, we do not require a bound on $u$ or its gradient.
For $n\ge 2$, the upper bound for $q$ is sharp (see \Cref{prop:graph-sharpness}).

\smallskip
The paper is organized as follows.
In \Cref{sec:framework} we give examples of kernels satisfying \eqref{eq:intro-kernel} and define weak supersolutions.
We also verify the admissibility of the test functions and derive the cutoff estimates.
\Cref{sec:picone} is devoted to the Picone inequalities and the interaction between the zero set and the positivity set of a supersolution.
The proof of \Cref{thm:Liouville} is given in \Cref{sec:picone-branch} for $0<q\le p-1$ and in \Cref{sec:negative-branch} for $q>p-1$.
Finally, in \Cref{sec:applications} we apply our argument to the nonlocal mean curvature of entire graphs.

\section{Function spaces and cutoff estimates}\label{sec:framework}

We refer to \cite{DiCastroKuusiPalatucci14,DiNezzaPalatucciValdinoci12} for general background on fractional Sobolev spaces and nonlocal equations.

Throughout this paper, we denote by $C$ a positive constant which may vary from line to line. Unless otherwise stated, it depends only on $n,s,p,\La$ and the exponents fixed in the argument.

We use the following notation.
\begin{align}
J_p(t):=|t|^{p-2}t,\qquad
\de v(x,y):=v(x)-v(y),\qquad
\si v(x,y):=v(x)+v(y).
\end{align}
We often omit $x,y$ when there is no confusion.

For an open set $D\su \R^n$, we define the fractional Sobolev seminorm by
\begin{align}
[v]_{W^{s,p}(D)}^p:=\iint_{D\ti D}\fr{|\de v(x,y)|^p}{|x-y|^{n+sp}}\,dy\,dx.
\end{align}
We say that $v\in W^{s,p}_{\mathrm{loc}}(\R^n)$ if $v\in L^p(D)$ and $[v]_{W^{s,p}(D)}<\infty$ for every bounded open set $D\Subset\R^n$. We also make use of the tail space defined by
\begin{align}
L^{p-1}_{sp}(\R^n):=\left\{v\in L^{p-1}_{\mathrm{loc}}(\R^n):\int_{\R^n}\fr{|v(x)|^{p-1}}{(1+|x|)^{n+sp}}\,dx<\infty\right\}.
\end{align}

\begin{assumption}\label{ass:kernel}
Let $K\colon\R^n\ti \R^n\ra [0,\infty)$ be a measurable kernel satisfying $K(x,y)=K(y,x)$ almost everywhere. Assume that there exists a constant $\La>0$ such that
\begin{align}\label{eq:kernel-bound}
0\le K(x,y)\le \La|x-y|^{-n-sp}
\end{align}
for almost every $(x,y)\in \R^{2n}$.
\end{assumption}

Throughout this paper, we assume that $K$ satisfies \Cref{ass:kernel}. Note that $K$ may vanish on a set of positive measure.

\begin{examples}
Let $a\colon\R^n\ti \R^n\ra [0,\La]$ be measurable and symmetric, and let $m\colon[0,\infty)\ra [0,1]$ be measurable.
We define $K_{a,m}(x,x)=0$ and, for $x\ne y$, we set
\begin{align}
K_{a,m}(x,y)
:=\fr{a(x,y)m(|x-y|)}{|x-y|^{n+sp}}.
\end{align}
Note that $K_{a,m}$ satisfies \Cref{ass:kernel} since $a$ is symmetric and $0\le a(x,y)m(|x-y|)\le \La$.
Hence, we can apply \Cref{thm:Liouville} to $\mathcal L_{K_{a,m},p}$.
We give some examples by choosing $a$ and $m$ as follows.
\begin{enumerate}
\item[(a)] \emph{Fractional $p$-Laplacian.} If we take $a\equiv a_0$ for some $0<a_0\le \La$ and $m\equiv1$, then we obtain $(-\Delta_p)^s$ up to a normalization constant.
\item[(b)] \emph{Anisotropic kernels.} For $n\ge 2$, let $\om:\bS^{n-1}\ra [0,\La]$ be a measurable, even function which may vanish on a portion of the sphere.
We define $a(x,x)=0$ and, for $x\ne y$, we set
\begin{align*}
a(x,y)=\om\left(\fr{x-y}{|x-y|}\right).
\end{align*}
When $p=2$ and $m\equiv1$, this class includes the kernels with conical diffusion studied by Birindelli, Du, and Galise \cite[(1.1), (1.4)--(1.6)]{BirindelliDuGalise25}.
For instance, if we take $\om(\theta)=\La\mathbf1_{\{|\theta\cdot e|\ge t\}}$ for some $e\in \bS^{n-1}$ and $0<t<1$, then the interaction is restricted to the double cone $|(y-x)\cdot e|\ge t|y-x|$.
\item[(c)] \emph{Non-translation-invariant kernels.} We may take $a(x,y)=\rho(x)\rho(y)$, where $0\le \rho\le \sqrt\La$ is measurable and may vanish on a set of positive measure.
\item[(d)] \emph{Finite-range and exponentially tempered kernels.} For $R_0,\mu>0$, we take
\begin{align*}
m(r)=\mathbf1_{(0,R_0)}(r)
\qquad\text{and}\qquad
m(r)=e^{-\mu r},
\end{align*}
respectively.
For certain finite-range kernels, Fazly and Sire \cite{FazlySire19} proved a Liouville theorem for bounded solutions with a nonnegative right-hand side in the case $p\ge 2$ and $n\le p$.
\item[(e)] \emph{Bounded convolution kernels.} Let $J\in L^\infty(\R^n)$ be a nonnegative, even function such that $\supp J\su B_{R_0}$ for some $R_0>0$.
Taking $m\equiv1$ and $a(x,y)=J(x-y)|x-y|^{n+sp}$, we obtain $K_{a,m}(x,y)=J(x-y)$ off the diagonal. Here, $a$ is symmetric and satisfies $a\le \|J\|_{L^\infty}R_0^{n+sp}$ since $J$ is even and supported in $B_{R_0}$.
Observe that for $u\in L^{p-1}_{\mathrm{loc}}(\R^n)$, the integral
\begin{align}
\mathcal L_{J,p}u(x):=\int_{B_{R_0}(x)} J_p(u(x)-u(y))J(x-y)\,dy
\end{align}
converges absolutely for almost every $x$ since $J$ is bounded.
Therefore, \Cref{thm:Liouville} applies to nonnegative weak supersolutions of $\mathcal L_{J,p}u=u^q$ in the sense of \Cref{def:weaksol}.
\end{enumerate}
\end{examples}

\begin{definition}\label{def:weaksol}
Let $q>0$. A measurable function $u\colon\R^n\ra [0,\infty)$ is said to satisfy $\mathcal L_{K,p}u\ge u^q$ weakly in $\R^n$ if
\begin{align}
u\in W^{s,p}_{\mathrm{loc}}(\R^n)
\cap L^{p-1}_{sp}(\R^n)
\cap L^q_{\mathrm{loc}}(\R^n)
\end{align}
and
\begin{align}\label{eq:weak-form}
\fr{1}{2}\iint_{\R^{2n}}
J_p(\de u)\,\de\vp\,K(x,y)\,dy\,dx
\ge \int_{\R^n}u^q\vp\,dx
\end{align}
holds for any nonnegative $\vp\in C_c^\infty(\R^n)$.
In this case, we call $u$ a \emph{nonnegative weak supersolution} of $\mathcal L_{K,p}u=u^q$ in $\R^n$.
\end{definition}

The factor $1/2$ is due to the normalization in \eqref{eq:intro-operator}.
Note that the double integral in \eqref{eq:weak-form} converges absolutely for any $\vp\in C_c^\infty(\R^n)$ by the local Sobolev regularity and the tail condition.
Since $u^q\in L^1_{\mathrm{loc}}(\R^n)$, the right-hand side is also finite.

\subsection{Admissible test functions}

The following lemma allows us to use \eqref{eq:weak-form} with test functions of the form $(u+\e)^{-\al}\ze$, where $0\le \ze\in W^{s,p}(\R^n)\cap L^\infty(\R^n)$ has compact support.

\begin{lemma}[Admissibility]\label{lem:admissible-test}
Let $q>0$, and suppose that $u$ is a nonnegative weak supersolution of $\mathcal L_{K,p}u=u^q$ in $\R^n$ in the sense of \Cref{def:weaksol}.
For $\e,\al>0$ and a compactly supported function $0\le \ze\in W^{s,p}(\R^n)\cap L^\infty(\R^n)$, we define
\begin{align}
\Ph_\e:=(u+\e)^{-\al}\ze\ge 0.
\end{align}
Then $\Ph_\e$ is a bounded function with compact support and belongs to $W^{s,p}(\R^n)$.
Moreover, \eqref{eq:weak-form} holds for $\vp=\Ph_\e$.
\end{lemma}

\begin{proof}
Fix $\e,\al>0$.
We first observe that the function $F_\e(t)=(t+\e)^{-\al}$ is bounded and Lipschitz on $[0,\infty)$ with
\begin{align}
\|F_\e\|_{L^\infty([0,\infty))}\le \e^{-\al},\qquad
\operatorname{Lip}(F_\e)\le \al\e^{-\al-1}.
\end{align}
Thus, $\Ph_\e=F_\e(u)\ze\ge 0$ is bounded and has support in $\supp\ze$.
Let $D$ be a bounded open set such that $\supp\ze\Subset D$.
Then, for almost every $(x,y)\in D\ti D$, we have
\begin{align}
|\de\Ph_\e|
\le \e^{-\al}|\de\ze|
+\al\e^{-\al-1}\|\ze\|_{L^\infty(\R^n)}|\de u|.
\end{align}
Since $u\in W^{s,p}(D)$ and $\ze\in W^{s,p}(\R^n)$, it follows that $[\Ph_\e]_{W^{s,p}(D)}<\infty$.

For the interaction with $\R^n\sm D$, observe that $\supp\ze$ and $\R^n\sm D$ are a positive distance apart. Hence, we have
\begin{align}\label{eq:admissible-support}
\int_{\supp\ze}\int_{\R^n\sm D}
\fr{|\Ph_\e(x)|^p}{|x-y|^{n+sp}}\,dy\,dx
\le C\|\Ph_\e\|_{L^p(\R^n)}^p<\infty,
\end{align}
where $C$ depends only on $n,s,p$ and the distance between the two sets.
Interchanging $x$ and $y$ gives the same integral as in \eqref{eq:admissible-support}. Moreover, the integrand in the seminorm vanishes when both points lie outside $D$.
Combining these estimates, we conclude that $\Ph_\e\in W^{s,p}(\R^n)$.

We now show that \eqref{eq:weak-form} holds for $\vp=\Ph_\e$ by approximation.
Convolving $\Ph_\e$ with nonnegative mollifiers of sufficiently small support and passing to a subsequence, we obtain a sequence $0\le \Ph_j\in C_c^\infty(D)$ satisfying
\begin{align}
\Ph_j\longrightarrow \Ph_\e
\qu \text{in }W^{s,p}(\R^n)\text{ and almost everywhere in }\R^n, \notag\\
\sup_j\|\Ph_j\|_{L^\infty(\R^n)}
\le \|\Ph_\e\|_{L^\infty(\R^n)}.
\label{eq:admissible-approx}
\end{align}

To pass to the limit in the double integral, let $D'$ be a bounded open set such that $D\Subset D'$.
On $D'\ti D'$, it follows from H\"older's inequality and \eqref{eq:kernel-bound} that
\begin{align}
&\iint_{D'\ti D'}|\de u|^{p-1}
|\de(\Ph_j-\Ph_\e)|K(x,y)\,dy\,dx \notag\\
&\qquad\le \La[u]_{W^{s,p}(D')}^{p-1}
[\Ph_j-\Ph_\e]_{W^{s,p}(\R^n)}
\longrightarrow 0.
\label{eq:admissible-local}
\end{align}

Outside $D'\ti D'$, we observe that $\de(\Ph_j-\Ph_\e)$ vanishes unless one of the points belongs to $D$ and the other lies outside $D'$.
By the symmetry of $K$, it suffices to consider the integral over $D\ti (\R^n\sm D')$.
Since $D$ is bounded and $\dist(D,\R^n\sm D')>0$, we have the following estimate for $x\in D$ and $y\nin D'$.
\begin{align}\label{eq:admissible-weight}
|x-y|^{-n-sp}\le C(1+|y|)^{-n-sp}.
\end{align}
Note that $\Ph_j(y)=\Ph_\e(y)=0$ since both functions are supported in $D$.
Using \eqref{eq:kernel-bound} and \eqref{eq:admissible-weight} together with the inequality $|J_p(\de u)|\le C_p(u(x)^{p-1}+u(y)^{p-1})$, we obtain
\begin{align}
&\int_D\int_{\R^n\sm D'}
|J_p(\de u)|\,|\Ph_j(x)-\Ph_\e(x)|K(x,y)\,dy\,dx \notag\\
&\qu \le C\int_D\int_{\R^n\sm D'}
\fr{u(x)^{p-1}|\Ph_j(x)-\Ph_\e(x)|}{(1+|y|)^{n+sp}}\,dy\,dx \notag\\
&\qquad+C\int_D\int_{\R^n\sm D'}
\fr{u(y)^{p-1}|\Ph_j(x)-\Ph_\e(x)|}{(1+|y|)^{n+sp}}\,dy\,dx.
\end{align}
For the first term involving $u(x)^{p-1}$, we use the integrability of $(1+|y|)^{-n-sp}$ and apply H\"older's inequality on $D$ to obtain
\begin{align}
&\int_D\int_{\R^n\sm D'}
\fr{u(x)^{p-1}|\Ph_j(x)-\Ph_\e(x)|}{(1+|y|)^{n+sp}}\,dy\,dx \notag\\
&\qu \le C\int_D u(x)^{p-1}|\Ph_j(x)-\Ph_\e(x)|\,dx \notag\\
&\qu \le C\|u\|_{L^p(D)}^{p-1}
\|\Ph_j-\Ph_\e\|_{L^p(D)}.
\label{eq:admissible-x}
\end{align}

On the other hand, applying Tonelli's theorem to the term involving $u(y)^{p-1}$, we obtain
\begin{align}
&\int_D\int_{\R^n\sm D'}
\fr{u(y)^{p-1}|\Ph_j(x)-\Ph_\e(x)|}{(1+|y|)^{n+sp}}\,dy\,dx \notag\\
&\qu =\|\Ph_j-\Ph_\e\|_{L^1(D)}
\int_{\R^n\sm D'}\fr{u(y)^{p-1}}{(1+|y|)^{n+sp}}\,dy \notag\\
&\qu \le \|\Ph_j-\Ph_\e\|_{L^1(D)}
\int_{\R^n}\fr{u(y)^{p-1}}{(1+|y|)^{n+sp}}\,dy.
\label{eq:admissible-y}
\end{align}
Here the last integral is finite since $u\in L^{p-1}_{sp}(\R^n)$.
Combining \eqref{eq:admissible-x} and \eqref{eq:admissible-y}, we have
\begin{align}
&\int_D\int_{\R^n\sm D'}
|J_p(\de u)|\,|\Ph_j(x)-\Ph_\e(x)|K(x,y)\,dy\,dx \notag\\
&\qu \le C\|u\|_{L^p(D)}^{p-1}
\|\Ph_j-\Ph_\e\|_{L^p(D)} \notag\\
&\qquad+C\|\Ph_j-\Ph_\e\|_{L^1(D)}
\int_{\R^n}\fr{u(y)^{p-1}}{(1+|y|)^{n+sp}}\,dy
\longrightarrow 0,
\label{eq:admissible-tail}
\end{align}
where $C$ depends only on $n,s,p,\La,D,D'$.
Indeed, the first term tends to zero since $\Ph_j\ra \Ph_\e$ in $L^p(D)$.
Moreover, since $D$ has finite measure, we have
\begin{align}
\|\Ph_j-\Ph_\e\|_{L^1(D)}
\le |D|^{1-1/p}\|\Ph_j-\Ph_\e\|_{L^p(D)}
\longrightarrow 0.
\end{align}
Since the tail integral in \eqref{eq:admissible-tail} is finite, the second term also tends to zero.

It follows from \eqref{eq:admissible-local}, \eqref{eq:admissible-tail}, and symmetry that the left-hand side of \eqref{eq:weak-form} with $\vp=\Ph_j$ converges to that with $\vp=\Ph_\e$.
As for the right-hand side, observe that
\begin{align}
0\le u^q\Ph_j
\le \|\Ph_\e\|_{L^\infty(\R^n)}u^q\mathbf1_D
\in L^1(\R^n).
\end{align}
In view of \eqref{eq:admissible-approx}, we can now apply the dominated convergence theorem to the right-hand side.
Taking the limit in \eqref{eq:weak-form} with $\Ph_j$ as a test function completes the proof.
\end{proof}

\subsection{Cutoff functions}

Let $\eta\in C_c^\infty(B_2)$ be a radial function which is nonincreasing in $|x|$. We assume that $0\le \eta\le 1$ in the whole space and $\eta=1$ on $B_1$.
For $R>0$, we set $\eta_R(x):=\eta(x/R)$.
Then we have $0\le \eta_R\le 1$, $\eta_R=1$ on $B_R$, and $\supp \eta_R\Subset B_{2R}$.

\begin{lemma}[Basic cutoff estimates]\label{lem:cutoff-estimates}
For any $R>0$, we have
\begin{align}
w_R(x)
:=\int_{\R^n}|\eta_R(x)-\eta_R(y)|^pK(x,y)\,dy
\le CR^{-sp}\qquad\text{for a.e. }x\in \R^n,
\label{eq:pointwise-cutoff}\\
\iint_{\R^{2n}}|\eta_R(x)-\eta_R(y)|^pK(x,y)\,dy\,dx
\le CR^{n-sp}.
\label{eq:global-cutoff}
\end{align}
Moreover, for any $m\ge 1$ and any two points satisfying $\eta_R(x)\ge \eta_R(y)\ge 0$, we have
\begin{align}\label{eq:power-cutoff}
\eta_R(x)^m-\eta_R(y)^m
\le m\eta_R(x)^{m-1}\bigl(\eta_R(x)-\eta_R(y)\bigr).
\end{align}
Here, the constant $C$ depends only on $n,s,p,\La$ and $\|\D\eta\|_{L^\infty(\R^n)}$.
\end{lemma}

\begin{proof}
We first prove \eqref{eq:pointwise-cutoff}.
Fix $R>0$.
Since $0\le \eta\le 1$ and $\eta$ is Lipschitz, we have
\begin{align}
|\eta_R(x)-\eta_R(y)|
\le \min\left\{1,\|\D\eta\|_{L^\infty(\R^n)}\fr{|x-y|}{R}\right\}.
\end{align}
Using \eqref{eq:kernel-bound} and integrating in polar coordinates over the regions $|x-y|<R$ and $|x-y|\ge R$, we obtain
\begin{align}
w_R(x)
&\le C\left(R^{-p}\int_0^R r^{p-sp-1}\,dr
+\int_R^\infty r^{-sp-1}\,dr\right) \notag\\
&=C\left(\fr{1}{p-sp}+\fr{1}{sp}\right)R^{-sp}.
\end{align}
Note that both integrals are finite since $p-sp=p(1-s)>0$ and $sp>0$.

We now derive \eqref{eq:global-cutoff} from the pointwise estimate.
Since $\eta_R(x)-\eta_R(y)=0$ for $x,y\nin B_{2R}$, it follows from the symmetry of $K$ and the estimate for $w_R$ that
\begin{align}
\iint_{\R^{2n}}|\eta_R(x)-\eta_R(y)|^pK(x,y)\,dy\,dx
&\le 2\int_{B_{2R}}w_R(x)\,dx \notag\\
&\le CR^{-sp}|B_{2R}|=CR^{n-sp}.
\end{align}

Finally, we prove \eqref{eq:power-cutoff}.
The inequality reduces to $0\le 0$ when $\eta_R(x)=\eta_R(y)$, and it also holds when $\eta_R(y)=0<\eta_R(x)$ since $m\ge 1$.
For $\eta_R(x)>\eta_R(y)>0$, we have
\begin{align}
\eta_R(x)^m-\eta_R(y)^m
&=m\int_{\eta_R(y)}^{\eta_R(x)}t^{m-1}\,dt \notag\\
&\le m\eta_R(x)^{m-1}\bigl(\eta_R(x)-\eta_R(y)\bigr).
\end{align}
\end{proof}

\section{Picone estimates and the positivity set}\label{sec:picone}

In \Cref{subsec:picone}, we recall the discrete Picone inequality proved in \cite{BrascoFranzina14} and derive a weighted version.
In \Cref{subsec:positivity}, we use the discrete Picone inequality to show that the kernel vanishes almost everywhere on the product of the zero set and the positivity set of a nonnegative weak supersolution $u$.
Note that under \Cref{ass:kernel}, we cannot in general apply the strong maximum principle to conclude that $u>0$ (see \cite{JarohsWeth19} for sufficient conditions when $p=2$).
For this reason, we use $u+\e$ in the following estimates.

\subsection{Picone inequalities}\label{subsec:picone}

\begin{lemma}\label{lem:discrete-picone}
If $p>1$, $X,Y>0$, and $A,B\ge 0$, then
\begin{align}
J_p(X-Y)
\left(\fr{A^p}{X^{p-1}}-\fr{B^p}{Y^{p-1}}\right)
\le |A-B|^p.
\end{align}
\end{lemma}

\begin{proof}
By symmetry, we may assume that $X>Y$ since the left-hand side vanishes for $X=Y$.
Let $\la=Y/X\in (0,1)$.
By the convexity of $t\mapsto|t|^p$, we have
\begin{align}
A^p
=\left|(1-\la)\fr{A-B}{1-\la}
+\la\fr{B}{\la}\right|^p
\le \fr{|A-B|^p}{(1-\la)^{p-1}}
+\fr{B^p}{\la^{p-1}}.
\end{align}
Multiplying both sides by $(1-\la)^{p-1}$ and rearranging the terms, we obtain
\begin{align}
J_p(X-Y)\left(\fr{A^p}{X^{p-1}}-\fr{B^p}{Y^{p-1}}\right)
&=(1-\la)^{p-1}\left(A^p-\fr{B^p}{\la^{p-1}}\right) \notag\\
&\le |A-B|^p.
\end{align}
\end{proof}

In \Cref{sec:picone-branch}, where we consider the case $0<q\le p-1$, we will use test functions of the form $(u+\e)^{-\al}\ze^p$ with $\al\ge p-1$.
Using \Cref{lem:discrete-picone}, we obtain the following inequality, which holds for any $\al>0$.

\begin{lemma}
\label{lem:perturbed-picone}
Let $X,Y>0$, $A,B\ge 0$, and $\al>0$. Then
\begin{align}\label{eq:perturbed-picone}
J_p(X-Y)\bigl(X^{-\al}A^p-Y^{-\al}B^p\bigr)
\le C_{\al,p}(X+Y)^{p-1-\al}|A-B|^p.
\end{align}
\end{lemma}

\begin{proof}
We use \Cref{lem:discrete-picone} with a suitable change of variables.
Since the inequality is clear for $X=Y$, we may assume that $X>Y$ by symmetry.
Let
\begin{align}
\be:=\fr{\al}{p-1}>0.
\end{align}
Applying \Cref{lem:discrete-picone} with $X^\be$ and $Y^\be$ in place of $X$ and $Y$, respectively, we obtain
\begin{align}
(X^\be-Y^\be)^{p-1}\bigl(X^{-\al}A^p-Y^{-\al}B^p\bigr)
\le |A-B|^p,
\end{align}
where we have used $\be(p-1)=\al$.
Multiplying both sides by the positive quantity $((X-Y)/(X^\be-Y^\be))^{p-1}$, we have
\begin{align}\label{eq:perturbed-upper}
J_p(X-Y)\bigl(X^{-\al}A^p-Y^{-\al}B^p\bigr)
\le \left(\fr{X-Y}{X^\be-Y^\be}\right)^{p-1}|A-B|^p.
\end{align}

It remains to estimate the quotient on the right-hand side.
Let $r=Y/X\in (0,1)$.
Observe that if $\be\ge 1$, then $r^\be\le r$.
For $0<\be<1$, it follows from the concavity of the power function that $r^\be\le 1-\be(1-r)$.
In either case, we have
\begin{align}
X^\be-Y^\be
&=X^\be(1-r^\be) \notag\\
&\ge \min\{1,\be\}X^{\be-1}(X-Y).
\end{align}
Using this inequality in \eqref{eq:perturbed-upper} and noting that $(1-\be)(p-1)=p-1-\al$, we obtain
\begin{align}
J_p(X-Y)\bigl(X^{-\al}A^p-Y^{-\al}B^p\bigr)
\le C_{\al,p}X^{p-1-\al}|A-B|^p.
\end{align}
Since $X\le X+Y\le 2X$, we obtain \eqref{eq:perturbed-picone} by changing the constant $C_{\al,p}$ if necessary.
\end{proof}

\subsection{The positivity set}\label{subsec:positivity}

For a nonnegative function $u$, we denote its positivity set and zero set by
\begin{align}
P:=\{x\in \R^n:u(x)>0\},\qquad Z:=\R^n\sm P.
\end{align}

\begin{lemma}
\label{lem:zero-set-decoupling}
Let $u$ be a nonnegative weak supersolution of $\mathcal L_{K,p}u=u^q$ in $\R^n$ with $q>0$.
Then
\begin{align}\label{eq:zero-set-decoupling}
K(x,y)=0
\qquad\text{for a.e. }(x,y)\in Z\ti P.
\end{align}
\end{lemma}

\begin{proof}
We first derive an integral estimate independent of $\e$.
Let $B$ be any ball and choose $\ze\in C_c^\infty(\R^n)$ such that $0\le \ze\le 1$ and $\ze=1$ on $B$.
For $\e>0$, let
\begin{align}
Q_\e(x,y):=J_p(\de u)\,\de\bigl((u+\e)^{1-p}\ze^p\bigr).
\end{align}
Since $\ze^p$ is a bounded Lipschitz function with compact support, we can apply \Cref{lem:admissible-test} with $\al=p-1$ and the cutoff function $\ze^p$.
Thus, $Q_\e K$ is absolutely integrable, and it follows from the definition of a weak supersolution that
\begin{align}\label{eq:Q-bounds}
\fr{1}{2}\iint_{\R^{2n}}Q_\e K(x,y)\,dy\,dx
\ge \int_{\R^n}u^q(u+\e)^{1-p}\ze^p\,dx\ge 0.
\end{align}
Since $\de(u+\e)=\de u$, we apply \Cref{lem:discrete-picone} to $u(x)+\e$, $u(y)+\e$, $\ze(x)$, and $\ze(y)$ to obtain
\begin{align}\label{eq:Q-point}
Q_\e(x,y)\le F(x,y):=|\de\ze(x,y)|^p.
\end{align}
As $\ze\in W^{s,p}(\R^n)$, the upper bound on the kernel implies that $FK\in L^1(\R^{2n})$. By \eqref{eq:Q-point}, we have $F-Q_\e\ge 0$. Hence, it follows from \eqref{eq:Q-bounds} that
\begin{align}
0\le \iint_{\R^{2n}}(F-Q_\e)K(x,y)\,dy\,dx
&\le \iint_{\R^{2n}}FK(x,y)\,dy\,dx \notag\\
&\le \La[\ze]_{W^{s,p}(\R^n)}^p.
\label{eq:Q-defect}
\end{align}

We now use this estimate to show that the kernel vanishes almost everywhere on $(Z\cap B)\ti P$.
For each $m\in \mathbb N$, let $P_m=\{u\ge 1/m\}$ and $S_m=(Z\cap B)\ti P_m$.
On $S_m$, we have $\ze(x)=1$ and $u(x)=0$. Thus,
\begin{align}
Q_\e(x,y)
&=-u(y)^{p-1}\e^{1-p}
+\left(\fr{u(y)}{u(y)+\e}\right)^{p-1}\ze(y)^p \notag\\
&\le -m^{1-p}\e^{1-p}+1.
\end{align}
For $0<\e<1/m$, the quantity $m^{1-p}\e^{1-p}-1$ is positive.
Since $F\ge 0$, it follows from the above inequality and \eqref{eq:Q-defect} that
\begin{align}
\bigl(m^{1-p}\e^{1-p}-1\bigr)\iint_{S_m}K(x,y)\,dy\,dx
&\le \iint_{S_m}(F-Q_\e)K(x,y)\,dy\,dx \notag\\
&\le \La[\ze]_{W^{s,p}(\R^n)}^p.
\end{align}
Letting $\e\ra 0^+$, we obtain $\iint_{S_m}K(x,y)\,dy\,dx=0$ since the coefficient of the integral tends to infinity.
As $K\ge 0$, we have $K=0$ almost everywhere on $S_m$.
Now let $B=B_j$. Since $P_m\uparrow P$ and $B_j\uparrow\R^n$, we obtain \eqref{eq:zero-set-decoupling} by taking a countable union.\qedhere
\end{proof}

\section{The case \texorpdfstring{$0<q\le p-1$}{0 < q <= p - 1}}\label{sec:picone-branch}

Throughout this section, we assume that $u$ is a nonnegative weak supersolution of $\mathcal L_{K,p}u=u^q$ in $\R^n$ with $0<q\le p-1$.
If we take $(u+\e)^{-\al}\ze$ as a test function, then the term $u^q(u+\e)^{-\al}$ converges to $u^{q-\al}$ on $P$ as $\e\ra 0^+$.
On the other hand, the term involving the cutoff function contains the factor $(u(x)+u(y))^{p-1-\al}$ in the limit.
Since $p-1-\al\ge q-\al$, we cannot directly apply H\"older's inequality to absorb this term as we will do in \Cref{sec:negative-branch} for $q>p-1$.
We will take $\al\ge p-1$ and derive successive estimates for the inverse moments on $P$, starting with $|P\cap B_R|\le |B_R|$.
In particular, we do not need any restriction on $sp$.

Let
\begin{align}
\de:=p-1-q\ge 0.
\end{align}

For $\be\ge 0$ and $R>0$, we define
\begin{align}
I_\be(R):=\int_{P\cap B_R}u^{-\be}\,dx,
\qquad I_0(R)=|P\cap B_R|.
\end{align}
Note that for $\be>0$, the integral need not be finite a priori.

\begin{lemma}
\label{lem:inverse-iteration}
Let $R>0$ and $\tau\ge 0$. Suppose that $I_\tau(2R)<\infty$.
Then
\begin{align}
I_{\de+\tau}(R)
\le C_\tau R^{-sp}I_\tau(2R).
\end{align}
Here, $C_\tau$ is a constant depending only on $n,s,p,\La,\tau$.
\end{lemma}

\begin{proof}
Let $\eta$ be as in \Cref{lem:cutoff-estimates} with $\|\D\eta\|_{L^\infty(\R^n)}\le C(n)$.
For $\e>0$, the function
\begin{align}
\vp=(u+\e)^{-(p-1+\tau)}\eta_R^p
\end{align}
is an admissible test function. Indeed, since $\eta_R^p$ is Lipschitz and has compact support, we can apply \Cref{lem:admissible-test}.
Observe that the integrand of the double integral vanishes on $Z\ti Z$ since $\de u=0$. Moreover, by \Cref{lem:zero-set-decoupling} and the symmetry of the kernel, it vanishes almost everywhere on $(Z\ti P)\cup(P\ti Z)$.
Since we also have $u^q=0$ on $Z$, it follows from \eqref{eq:weak-form} that
\begin{align}\label{eq:inv-weak}
\fr{1}{2}\iint_{P\ti P}J_p(\de u)\,\de\vp\,K(x,y)\,dy\,dx
\ge \int_Pu^q(u+\e)^{-(p-1+\tau)}\eta_R^p\,dx.
\end{align}

To estimate $J_p(\de u)\,\de\vp$, we apply \Cref{lem:perturbed-picone} with $X=u(x)+\e$, $Y=u(y)+\e$, $A=\eta_R(x)$, $B=\eta_R(y)$, and $\al=p-1+\tau$. Then we have
\begin{align}
J_p(\de u)\,\de\vp
&=J_p(\de u)\left(
\fr{\eta_R(x)^p}{(u(x)+\e)^{p-1+\tau}}
-\fr{\eta_R(y)^p}{(u(y)+\e)^{p-1+\tau}}
\right) \notag\\
&\le C_\tau\bigl(u(x)+u(y)+2\e\bigr)^{-\tau}
|\de\eta_R|^p.
\end{align}
Combining this with \eqref{eq:inv-weak}, we obtain
\begin{align}
&\int_Pu^q(u+\e)^{-(p-1+\tau)}\eta_R^p\,dx \notag\\
&\qquad\le C_\tau\iint_{P\ti P}
\bigl(u(x)+u(y)+2\e\bigr)^{-\tau}
|\de\eta_R|^pK(x,y)\,dy\,dx.
\label{eq:inverse-epsilon}
\end{align}

We claim that the right-hand side is bounded independently of $\e$.
Indeed, as $\eta_R=0$ outside $B_{2R}$, the integrand vanishes on $(P\sm B_{2R})\ti (P\sm B_{2R})$.
Since the integrand is nonnegative, it suffices to estimate the integrals over $(P\cap B_{2R})\ti P$ and $P\ti (P\cap B_{2R})$.
These two integrals are equal by symmetry.
Using the fact that $(u(x)+u(y)+2\e)^{-\tau}\le u(x)^{-\tau}$ on $P\ti P$ and applying \eqref{eq:pointwise-cutoff}, we obtain
\begin{align}
&\iint_{P\ti P}\bigl(u(x)+u(y)+2\e\bigr)^{-\tau}
|\de\eta_R|^pK(x,y)\,dy\,dx \notag\\
&\qquad\le 2\int_{P\cap B_{2R}}\int_P
\bigl(u(x)+u(y)+2\e\bigr)^{-\tau}
|\de\eta_R|^pK(x,y)\,dy\,dx \notag\\
&\qquad\le 2\int_{P\cap B_{2R}}u(x)^{-\tau}
\int_P|\de\eta_R(x,y)|^pK(x,y)\,dy\,dx \notag\\
&\qquad\le 2\int_{P\cap B_{2R}}u(x)^{-\tau}w_R(x)\,dx \notag\\
&\qquad\le CR^{-sp}I_\tau(2R)<\infty.
\end{align}
As $\e\ra 0^+$, the reaction factor increases pointwise to $u^{-(\de+\tau)}$ on $P$.
Since $\eta_R=1$ on $B_R$, the monotone convergence theorem applied to the left-hand side of \eqref{eq:inverse-epsilon} together with the above estimate gives
\begin{align}
I_{\de+\tau}(R)
\le \int_Pu^{-(\de+\tau)}\eta_R^p\,dx
\le C_\tau R^{-sp}I_\tau(2R).
\end{align}
\end{proof}

\begin{theorem}\label{thm:picone-range}
Suppose that $0<q\le p-1$.
Then every nonnegative weak supersolution of $\mathcal L_{K,p}u=u^q$ in $\R^n$ vanishes almost everywhere.
\end{theorem}

\begin{proof}
Let $\de=p-1-q\ge 0$. We first show by induction that $I_{k\de}(R)<\infty$ for any integer $k\ge 0$ and any $R>0$.
This is clear for $k=0$ since $I_0(R)=|P\cap B_R|\le |B_R|$.
Assume that $I_{k\de}(r)<\infty$ for every $r>0$ and some fixed integer $k\ge 0$. Applying \Cref{lem:inverse-iteration} with $\tau=k\de$, we obtain
\begin{align}\label{eq:inv-step}
I_{(k+1)\de}(R)
\le C_{k\de}R^{-sp}I_{k\de}(2R)<\infty.
\end{align}

Now, for any integer $N\ge 1$, we iterate \eqref{eq:inv-step} at the radii $R,2R,\ldots,2^{N-1}R$ to obtain
\begin{align}\label{eq:iterated-inverse}
I_{N\de}(R)
\le C_NR^{-Nsp}|P\cap B_{2^NR}|
\le C_NR^{n-Nsp}.
\end{align}
Here, the constant $C_N$ depends only on $N,n,s,p,q,\La$ and is independent of $R$.
Note that for $q=p-1$, we have $\de=0$, and the above inequality gives an estimate for $I_0(R)=|P\cap B_R|$.
Choose an integer $N$ such that $Nsp>n$.
It follows from \eqref{eq:iterated-inverse} that $I_{N\de}(R)\ra 0$ as $R\ra \infty$.
As $R\mapsto I_{N\de}(R)$ is nondecreasing, it must vanish identically.
Since $u^{-N\de}>0$ on $P$, we have $|P\cap B_R|=0$ for all $R>0$. This proves that $u=0$ almost everywhere in $\R^n$.\qedhere
\end{proof}

\section{The case \texorpdfstring{$q>p-1$}{q > p - 1}}\label{sec:negative-branch}

We now consider a nonnegative weak supersolution $u$ of $\mathcal L_{K,p}u=u^q$ in $\R^n$ with $q>p-1$.
In \Cref{subsec:negative-caccioppoli}, we first derive a Caccioppoli estimate by taking $(u+\e)^{-\al}\vp$ as a test function.
In \Cref{subsec:negative-range}, we choose $0<\al<p-1$ and combine the Caccioppoli estimate with the weak formulation. If $n>sp$ and $q<q_S$, or if $n\le sp$, we show that $\int_{B_R}u^q\,dx$ is bounded above by a constant times a negative power of $R$.
When $n>sp$ and $q=q_S$, the same argument gives $u\in L^q(\R^n)$. Using this integrability, we then show that $\int_{B_R}u^q\,dx\ra 0$ as $R\ra \infty$.

\subsection{Caccioppoli estimate}\label{subsec:negative-caccioppoli}

We first observe that for any $a,b\ge 0$ with $a+b>0$,
\begin{align}\label{eq:quotient-bound}
0\le \fr{|a-b|^p}{(a+b)^{p-1}}\le a+b.
\end{align}

\begin{lemma}\label{lem:negative-algebra}
Let $\al>0$.
Then there exist constants $c_{\al,p},C_{\al,p}>0$ depending only on $\al,p$ such that for any $A,B>0$ and $a,b\ge 0$, we have
\begin{align}
&J_p(A-B)\bigl(A^{-\al}a-B^{-\al}b\bigr)
\notag\\
&\qu \le
-c_{\al,p}|A-B|^p(A+B)^{-\al-1}(a+b)
+C_{\al,p}(A+B)^{p-1-\al}
\fr{|a-b|^p}{(a+b)^{p-1}}
\mathbf1_{\{(A-B)(a-b)>0\}}.
\label{eq:negative-algebra}
\end{align}
By \eqref{eq:quotient-bound}, the quotient on the right-hand side extends continuously to $a=b=0$ with value zero.
\end{lemma}

\begin{proof}
If $A=B$ or $a+b=0$, both sides of the inequality vanish.
By symmetry, we may assume that $A>B$ and $a+b>0$.
Let $t=B/A\in (0,1)$ and $d=(a-b)/(a+b)\in [-1,1]$.
Then the left-hand side of \eqref{eq:negative-algebra} can be written as
\begin{align}
\fr{(a+b)A^{p-1-\al}(1-t)^{p-1}}{2}
\left[1-t^{-\al}+d(1+t^{-\al})\right].
\end{align}
It suffices to show that
\begin{align}\label{eq:negative-reduced}
(1-t)^{p-1}\left[1-t^{-\al}+d(1+t^{-\al})\right]
\le -c(1-t)^p+C|d|^p\mathbf1_{\{d>0\}}.
\end{align}
Indeed, dividing the right-hand side of \eqref{eq:negative-algebra} by $(a+b)A^{p-1-\al}/2$, we obtain
\begin{align}
-2c_{\al,p}(1-t)^p(1+t)^{-\al-1}
+2C_{\al,p}(1+t)^{p-1-\al}|d|^p\mathbf1_{\{d>0\}}.
\end{align}
Since $1\le 1+t\le 2$, the powers of $1+t$ are bounded above and below by positive constants depending only on $\al,p$.
Thus, the desired inequality follows by taking $c_{\al,p}$ sufficiently small and $C_{\al,p}$ sufficiently large.

By convexity, we have
\begin{align}
t^{-\al}-1\ge \al(1-t).
\end{align}
Let $d_+=\max\{d,0\}$.
Noting that $1-d\ge 0$, we obtain
\begin{align}
1-t^{-\al}+d(1+t^{-\al})
&=-(1-d)(t^{-\al}-1)+2d \notag\\
&\le -\al(1-t)+\bigl[\al(1-t)+2\bigr]d \notag\\
&\le -\al(1-t)+(\al+2)d_+.
\label{eq:negative-small-d}
\end{align}
Moreover, by Young's inequality, we have
\begin{align}
(\al+2)(1-t)^{p-1}d_+
\le \fr{\al}{2}(1-t)^p+C_{\al,p}d_+^p.
\end{align}
Multiplying \eqref{eq:negative-small-d} by $(1-t)^{p-1}$ and using the above inequality, we obtain \eqref{eq:negative-reduced} with $c=\al/2$ since $d_+^p=|d|^p\mathbf1_{\{d>0\}}$.
\end{proof}

For a nonnegative function $\vp$ with compact support, we define
\begin{align}\label{eq:alignment-set}
\mathcal A_\vp
:=\{(x,y)\in \R^{2n}:
\de u(x,y)\,\de\vp(x,y)>0\}.
\end{align}
This is the set of pairs for which the two differences are nonzero and have the same sign.

\begin{proposition}
\label{prop:negative-caccioppoli}
Let $u$ be a nonnegative weak supersolution of $\mathcal L_{K,p}u=u^q$ in $\R^n$, and let $\al>0$ and $0\le \vp\in C_c^\infty(\R^n)$.
For any $\e>0$, set $u_\e=u+\e$.
Then
\begin{align}
&c_{\al,p}\iint_{\R^{2n}}
|\de u|^p(\si u_\e)^{-\al-1}
\si\vp\,K\,dy\,dx
+\int_{\R^n}u^qu_\e^{-\al}\vp\,dx
\notag\\
&\qquad\le
C_{\al,p}\iint_{\mathcal A_\vp}
(\si u_\e)^{p-1-\al}
\fr{|\de\vp|^p}{(\si\vp)^{p-1}}
K\,dy\,dx,
\label{eq:negative-caccioppoli}
\end{align}
where the constants $c_{\al,p},C_{\al,p}>0$ depend only on $\al,p$.
\end{proposition}

\begin{proof}
We may assume that the right-hand side of \eqref{eq:negative-caccioppoli} is finite.
By \Cref{lem:admissible-test}, we can take $u_\e^{-\al}\vp$ as a test function and obtain
\begin{align}\label{eq:negative-tested-weak}
\int_{\R^n}u^qu_\e^{-\al}\vp\,dx
\le \fr{1}{2}\iint_{\R^{2n}}
J_p(\de u)\,\de(u_\e^{-\al}\vp)K\,dy\,dx.
\end{align}
Note that $u_\e^{-\al}\vp$ is bounded and has compact support. Thus, the integral on the left-hand side is finite.

We now apply \Cref{lem:negative-algebra} with $A=u_\e(x)$, $B=u_\e(y)$, $a=\vp(x)$, and $b=\vp(y)$.
Since $\de u_\e=\de u$, we have
\begin{align}
J_p(\de u)\,\de(u_\e^{-\al}\vp)
&\le -c_{\al,p}|\de u|^p(\si u_\e)^{-\al-1}\si\vp \notag\\
&\qu +C_{\al,p}(\si u_\e)^{p-1-\al}
\fr{|\de\vp|^p}{(\si\vp)^{p-1}}\mathbf1_{\mathcal A_\vp}.
\label{eq:negative-energy-bound}
\end{align}
Multiplying both sides by $K$, we see that the left-hand side is absolutely integrable by \Cref{lem:admissible-test} and the last term is integrable by assumption.
Thus, the first term on the right-hand side is also integrable.
Integrating \eqref{eq:negative-energy-bound} and using \eqref{eq:negative-tested-weak}, we obtain \eqref{eq:negative-caccioppoli} after changing the constants.
\end{proof}

\subsection{Proof of the Liouville theorem}\label{subsec:negative-range}

\begin{theorem}\label{thm:negative-range}
Let $q>p-1$. Assume that $n>sp$ and $q\le q_S$, or that $n\le sp$.
Then every nonnegative weak supersolution of $\mathcal L_{K,p}u=u^q$ in $\R^n$ vanishes almost everywhere.
\end{theorem}

\begin{proof}
Let $\al>0$ and let $k>p$ be an integer. We will specify both exponents below.
For $R>0$, let $\vp_R:=\eta_R^k$, where $\eta_R$ is the cutoff function defined in \Cref{sec:framework}.
Since $k$ is a positive integer, we have $\vp_R\in C_c^\infty(\R^n)$.
For $0<\e\le 1$, let $u_\e=u+\e$.
Applying \Cref{prop:negative-caccioppoli} with $\vp=\vp_R$, we obtain
\begin{align}
&c_{\al,p}\iint_{\R^{2n}}|\de u|^p
(\si u_\e)^{-\al-1}\si\vp_R\,K\,dy\,dx
+\int_{\R^n}u^qu_\e^{-\al}\vp_R\,dx \notag\\
&\qquad\le C_{\al,p}\iint_{\mathcal A_{\vp_R}}
(\si u_\e)^{p-1-\al}
\fr{|\de\vp_R|^p}{(\si\vp_R)^{p-1}}K\,dy\,dx.
\label{eq:case3-raw}
\end{align}

To estimate the right-hand side, recall from \eqref{eq:alignment-set} that
\begin{align}
\mathcal A_{\vp_R}
=\{(x,y)\in \R^{2n}:\de u(x,y)\,\de\vp_R(x,y)>0\}.
\end{align}
Observe that if $(x,y)\in \mathcal A_{\vp_R}$ and $\eta_R(x)>\eta_R(y)$, then $u(x)>u(y)$, $x\in B_{2R}$, and $0<\eta_R(x)\le 1$.
In particular, $u_\e(x)\le \si u_\e\le 2u_\e(x)$. Moreover, it follows from \eqref{eq:power-cutoff} that
\begin{align}
|\de\vp_R|\le k\eta_R(x)^{k-1}|\de\eta_R|.
\end{align}
Since $\si\vp_R\ge \eta_R(x)^k>0$, we obtain
\begin{align}\label{eq:case3-power-quotients}
\fr{|\de\vp_R|^p}{(\si\vp_R)^{p-1}}
\le k^p\eta_R(x)^{k-p}|\de\eta_R|^p.
\end{align}
Using both bounds for $\si u_\e$, we see that $(\si u_\e)^{p-1-\al}\le 2^{p-1}u_\e(x)^{p-1-\al}$ for any $\al>0$.
Recall from \eqref{eq:pointwise-cutoff} that the function $w_R(x)=\int_{\R^n}|\eta_R(x)-\eta_R(y)|^pK(x,y)\,dy$ satisfies $w_R(x)\le CR^{-sp}$ for almost every $x$.
By symmetry, the integral over $\mathcal A_{\vp_R}$ is twice that over $\mathcal A_{\vp_R}\cap\{(x,y):\eta_R(x)>\eta_R(y)\}$.
We now apply \eqref{eq:case3-power-quotients} and the above estimate for $(\si u_\e)^{p-1-\al}$. Enlarging the domain of integration to $B_{2R}\ti \R^n$, we obtain
\begin{align}\label{eq:case3-cutoff-bound}
\iint_{\mathcal A_{\vp_R}}(\si u_\e)^{p-1-\al}
\fr{|\de\vp_R|^p}{(\si\vp_R)^{p-1}}K\,dy\,dx
\le 2^pk^p\int_{B_{2R}}u_\e^{p-1-\al}\eta_R^{k-p}w_R\,dx.
\end{align}
Note that $p-1-\al<q$ and $u_\e\ge \e$. Hence, $u_\e^{p-1-\al}\le C_{\al,\e}(1+u^q)$ for each fixed $\e>0$.
Since $k>p$, it follows that the right-hand side of \eqref{eq:case3-cutoff-bound} is finite.
We denote by $c_{\al,p}G_{\e,R}$ the first term on the left-hand side of \eqref{eq:case3-raw}.
From \eqref{eq:case3-raw} and \eqref{eq:case3-cutoff-bound}, we deduce that $G_{\e,R}<\infty$.

We now combine the Caccioppoli estimate with the weak formulation to bound the following integral. Let
\begin{align}
Y_R:=\int_{\R^n}u^q\vp_R\,dx<\infty.
\end{align}
Since $J_p(\de u)\de\vp_R\le 0$ outside $\mathcal A_{\vp_R}$, we obtain from \eqref{eq:weak-form} with the test function $\vp_R$ that
\begin{align}
Y_R
&\le \fr{1}{2}\iint_{\R^{2n}}J_p(\de u)\,\de\vp_R\,K\,dy\,dx \notag\\
&\le \fr{1}{2}\iint_{\mathcal A_{\vp_R}}|\de u|^{p-1}|\de\vp_R|K\,dy\,dx.
\label{eq:case3-plain-test}
\end{align}
In order to apply H\"older's inequality on $\mathcal A_{\vp_R}$, let
\begin{align}
a:=p-1-\al,\qquad b:=(\al+1)(p-1).
\end{align}
Observe that on $\mathcal A_{\vp_R}$, we have $\de\vp_R\ne 0$ and hence $\si\vp_R>0$. Thus, we can write
\begin{align}\label{eq:case3-holder-factors}
|\de u|^{p-1}|\de\vp_R|
=\left[|\de u|^p(\si u_\e)^{-\al-1}\si\vp_R\right]^{(p-1)/p}
\left[(\si u_\e)^b
\fr{|\de\vp_R|^p}{(\si\vp_R)^{p-1}}\right]^{1/p}.
\end{align}
Note also that
\begin{align}\label{eq:case3-ab-identity}
a(p-1)+b=p(p-1).
\end{align}

To ensure that $0<a<b<q$, we choose $\al$ satisfying
\begin{align}
0<\al<
\min\left\{p-1,\fr{q-p+1}{p-1}\right\}.
\end{align}
Since $0<b<q$, we may take $k=\lceil pq/(q-b)\rceil>p$. Then
\begin{align}\label{eq:case3-ML}
k-p\ge \fr{kb}{q}.
\end{align}
Moreover, since $0<a<b$, we have $k-p\ge ka/q$.
Here and henceforth, $C$ denotes a generic positive constant independent of $R$ and $\e$.
Since $0\le \eta_R\le 1$, it follows from \eqref{eq:case3-ML} that
\begin{align}\label{eq:case3-cutoff-weights}
\eta_R(x)^{k-p}\le \vp_R(x)^{r/q}
\qquad\text{for }r=a,b.
\end{align}
For $r=a,b$ and $0\le \e\le 1$, let
\begin{align}
E_r(R,\e):=\int_{B_{2R}}(u+\e)^r
\vp_R^{r/q}w_R\,dx.
\end{align}
Recall that for $(x,y)\in \mathcal A_{\vp_R}$ with $\eta_R(x)>\eta_R(y)$, we have $\si u_\e\le 2u_\e(x)$. In particular, $(\si u_\e)^r\le 2^r u_\e(x)^r$ for $r=a,b$.
By symmetry, it follows from \eqref{eq:case3-power-quotients} and \eqref{eq:case3-cutoff-weights} that
\begin{align}
\iint_{\mathcal A_{\vp_R}}(\si u_\e)^r
\fr{|\de\vp_R|^p}{(\si\vp_R)^{p-1}}K\,dy\,dx
&\le C\int_{B_{2R}}u_\e^r\eta_R^{k-p}w_R\,dx \notag\\
&\le CE_r(R,\e),\qquad r=a,b.
\label{eq:case3-Xeps}
\end{align}
Since $0<a,b<q$ and $w_R\le CR^{-sp}$, the integrand of $E_r(R,\e)$ on $B_{2R}$ is bounded for all $0\le \e\le 1$ by $CR^{-sp}(1+u^q)$.

Dropping the second term on the left-hand side of \eqref{eq:case3-raw} and using \eqref{eq:case3-Xeps} with $r=a$, we obtain
\begin{align}\label{eq:case3-caccioppoli}
G_{\e,R}=\iint_{\R^{2n}}|\de u|^p
(\si u_\e)^{-\al-1}\si\vp_R\,K\,dy\,dx
\le CE_a(R,\e)<\infty.
\end{align}
Using \eqref{eq:case3-holder-factors} in \eqref{eq:case3-plain-test}, we now apply H\"older's inequality on $\mathcal A_{\vp_R}$ with exponents $p/(p-1)$ and $p$ with respect to the measure $K(x,y)\,dy\,dx$.
Combining this with \eqref{eq:case3-caccioppoli} and \eqref{eq:case3-Xeps} for $r=b$, we have
\begin{align}
Y_R
&\le \fr{1}{2}G_{\e,R}^{(p-1)/p}
\left[\iint_{\mathcal A_{\vp_R}}(\si u_\e)^b
\fr{|\de\vp_R|^p}{(\si\vp_R)^{p-1}}K\,dy\,dx\right]^{1/p} \notag\\
&\le CG_{\e,R}^{(p-1)/p}E_b(R,\e)^{1/p}
\le CE_a(R,\e)^{(p-1)/p}E_b(R,\e)^{1/p}.
\label{eq:case3-two-tests}
\end{align}

The function $CR^{-sp}(1+u^q)$ is an integrable majorant on the domain of integration for $r=a,b$. Thus, by the dominated convergence theorem, $E_r(R,\e)\ra E_r(R,0)$ as $\e\ra 0^+$. Passing to the limit in \eqref{eq:case3-two-tests}, we obtain
\begin{align}\label{eq:case3-master}
Y_R\le CE_a(R,0)^{(p-1)/p}E_b(R,0)^{1/p}.
\end{align}

We now estimate $E_r(R,0)$ in terms of $Y_R$.
For $r=a,b$, using $w_R\le CR^{-sp}$ and applying H\"older's inequality, we have
\begin{align}
E_r(R,0)\le CR^{-sp}|B_{2R}|^{1-r/q}Y_R^{r/q}
\le CR^{n-sp-nr/q}Y_R^{r/q}.
\end{align}
Substituting this estimate into \eqref{eq:case3-master} and recalling \eqref{eq:case3-ab-identity}, we obtain
\begin{align}\label{eq:case3-critical-scale}
Y_R\le CR^\ga Y_R^{(p-1)/q},
\qquad
\ga:=n-sp-\fr{n(p-1)}{q}.
\end{align}
Observe that if $n>sp$ and $q<q_S$, or if $n\le sp$, then $\ga<0$.
Since $Y_R<\infty$ and $(p-1)/q<1$, we deduce that
\begin{align}
Y_R\le (CR^\ga)^{q/(q-p+1)}\longrightarrow 0
\qquad\text{as }R\ra \infty.
\end{align}
Recall that $\vp_R=1$ on $B_R$. Hence, $\int_{B_\rho}u^q\,dx\le Y_R$ for any fixed $\rho>0$ and all $R\ge \rho$.
Letting $R\ra \infty$, we obtain $u=0$ almost everywhere.

We now consider the case when $n>sp$ and $q=q_S$. In this case, $\ga=0$.
Thus, from \eqref{eq:case3-critical-scale} we only obtain $Y_R\le C^{q/(q-p+1)}$ for all $R>0$.
Since $\int_{B_R}u^q\,dx\le Y_R$, we deduce by letting $R\ra \infty$ that
\begin{align}\label{eq:case3-global-Lq}
\int_{\R^n}u^q\,dx<\infty.
\end{align}
We use this integrability to show that for any $0<r<q$,
\begin{align}\label{eq:case3-little-o}
\int_{B_{2R}}u^r\,dx=o\bigl(R^{n(1-r/q)}\bigr)
\qquad\text{as }R\ra \infty.
\end{align}
Indeed, fix $T>0$ and let $\be=n(1-r/q)>0$.
For $R>T$, applying H\"older's inequality on $B_{2R}\sm B_T$, we obtain
\begin{align}
R^{-\be}\int_{B_{2R}}u^r\,dx
&\le R^{-\be}\int_{B_T}u^r\,dx
+R^{-\be}|B_{2R}|^{1-r/q}
\left(\int_{\R^n\sm B_T}u^q\,dx\right)^{r/q} \notag\\
&\le R^{-\be}\int_{B_T}u^r\,dx
+C\left(\int_{\R^n\sm B_T}u^q\,dx\right)^{r/q}.
\end{align}
Keeping $T$ fixed and letting $R\ra \infty$, we see that the first term on the right-hand side tends to zero.
We then let $T\ra \infty$ and use \eqref{eq:case3-global-Lq} to conclude that the second term also tends to zero. This proves \eqref{eq:case3-little-o}.
Applying this estimate with $r=a,b$ and using $0\le \vp_R\le 1$ and $w_R\le CR^{-sp}$, we deduce that
\begin{align}
E_r(R,0)=o\bigl(R^{n-sp-nr/q}\bigr),\qquad r=a,b.
\end{align}
Combining \eqref{eq:case3-master} and \eqref{eq:case3-ab-identity}, we obtain $Y_R=o(R^\ga)=o(1)$.
Since $\int_{B_\rho}u^q\,dx\le Y_R$ for $R\ge \rho$, we conclude that $u=0$ almost everywhere, which completes the proof.
\end{proof}

\begin{proof}[Proof of \Cref{thm:Liouville}]
The conclusion follows from \Cref{thm:picone-range} for $0<q\le p-1$ and from \Cref{thm:negative-range} for $q>p-1$.
\end{proof}

\section{Application to the nonlocal mean curvature of graphs}
\label{sec:applications}

In this section we establish a Liouville theorem for the nonlocal mean curvature of entire graphs. Given a function $u$, we will associate with its graph a symmetric kernel $K_u$ depending on the difference quotients of $u$.
Observe that these quotients may be unbounded. In this case the kernel $K_u$ cannot satisfy $K_u(x,y)\ge \la|x-y|^{-n-1-s}$ for any $\la>0$.
To use the upper bound for $K_u$ as in the proof of \Cref{thm:Liouville}, we first need to establish the admissibility of the test functions.

For $0<s<1$, let
\begin{align*}
g_s(t)=(1+t^2)^{-(n+1+s)/2},\qquad
G_s(t)=\int_0^t g_s(\tau)\,d\tau.
\end{align*}
The nonlocal mean curvature of the graph is given by
\begin{align}\label{eq:graph-mean-curvature}
H_s[u](x)
:=\PV\int_{\R^n}G_s\left(\fr{u(x)-u(y)}{|x-y|}\right)
\fr{dy}{|x-y|^{n+s}},
\end{align}
provided that the principal value exists (see \cite[(1.6)]{CabreCozzi19}).

\begin{definition}\label{def:graph-supersolution}
Let $q>0$. We say that a nonnegative function $u\in W^{s,1}_{\mathrm{loc}}(\R^n)\cap L^q_{\mathrm{loc}}(\R^n)$ is a \emph{weak supersolution} of $H_s[u]=u^q$ in $\R^n$ if the inequality
\begin{align}\label{eq:weak-mean-curvature}
\fr{1}{2}\iint_{\R^{2n}}
G_s\left(\fr{u(x)-u(y)}{|x-y|}\right)
\fr{\vp(x)-\vp(y)}
{|x-y|^{n+s}}\,dy\,dx
\ge \int_{\R^n}u^q\vp\,dx
\end{align}
holds for any nonnegative $\vp\in C_c^\infty(\R^n)$.
\end{definition}

\begin{remark}
We remark that \Cref{def:weaksol} with $p=2$ and order $(1+s)/2$ requires that $u\in W^{(1+s)/2,2}_{\mathrm{loc}}(\R^n)\cap L^1_{1+s}(\R^n)$.
In \Cref{def:graph-supersolution}, however, we only assume that $u\in W^{s,1}_{\mathrm{loc}}(\R^n)\cap L^q_{\mathrm{loc}}(\R^n)$. In particular, we impose no growth assumption at infinity. Hence we cannot apply \Cref{thm:Liouville} directly.

We use $\lan H_s[u],\vp\ran$ to denote the left-hand side of \eqref{eq:weak-mean-curvature}.
Observing that $g_s(t)\le t^{-n-1-s}$ for $t\ge 1$, we have $|G_s|\le M_s:=\int_0^\infty g_s(t)\,dt<\infty$.
Hence for any $v\in W^{s,1}(\R^n)$, the absolute value of the integrand in $\lan H_s[u],v\ran$ is bounded above by $M_s|v(x)-v(y)|/|x-y|^{n+s}$.
It follows that the integral converges absolutely and
\begin{align}\label{eq:graph-bound}
|\lan H_s[u],v\ran|
\le \fr{M_s}{2}\iint_{\R^{2n}}\fr{|v(x)-v(y)|}{|x-y|^{n+s}}\,dy\,dx
= \fr{M_s}{2}[v]_{W^{s,1}(\R^n)}<\infty.
\end{align}
This estimate enables us to pass to the limit in the curvature term when the test functions converge in $W^{s,1}(\R^n)$. For the weak formulation, see also Cozzi and Lombardini \cite[Section~2.4]{CozziLombardini21}.
\end{remark}

\begin{theorem}\label{thm:nonlocal-mean-curvature}
Assume that $u$ is a nonnegative weak supersolution of $H_s[u]=u^q$ in $\R^n$.
If
\begin{align}\label{eq:graph-range}
n=1,\qu q>0,
\qquad\text{or}\qquad
n\ge 2,\qu 0<q\le \fr{n}{n-1-s},
\end{align}
then $u=0$ almost everywhere in $\R^n$.
\end{theorem}

\begin{proof}
We first verify \eqref{eq:weak-mean-curvature} for the test functions employed in the proof of \Cref{thm:Liouville}.
For this purpose, let $\e>0$ and let $\ze$ be a nonnegative Lipschitz function with compact support.
For $\al\ge 0$, we define $\Ph_\e=(u+\e)^{-\al}\ze$. Note that this includes $\ze$ itself for $\al=0$.
Let $D$ be a bounded open set satisfying $\supp\ze\Subset D$.
For almost every $(x,y)\in D\ti D$, we have
\begin{align*}
|\de\Ph_\e|
\le \e^{-\al}|\de\ze|
+\al\e^{-\al-1}\|\ze\|_{L^\infty(\R^n)}|\de u|.
\end{align*}
Since both $u$ and $\ze$ belong to $W^{s,1}(D)$, the integral over $D\ti D$ in $[\Ph_\e]_{W^{s,1}(\R^n)}$ is finite.
To estimate the remaining integral, we use the fact that the distance between $\supp\ze$ and $\R^n\sm D$ is positive. It follows that
\begin{align*}
\int_{\supp\ze}\int_{\R^n\sm D}
\fr{|\Ph_\e(x)|}{|x-y|^{n+s}}\,dy\,dx
\le C\|\Ph_\e\|_{L^1(\R^n)}<\infty,
\end{align*}
where the constant $C$ depends only on $n$, $s$, and the above distance. By interchanging $x$ and $y$, we obtain the same estimate. This proves that $\Ph_\e\in W^{s,1}(\R^n)$.

By mollifying $\Ph_\e$ and passing to a subsequence, we can find nonnegative functions $\Ph_j\in C_c^\infty(D)$ such that
\begin{align*}
\Ph_j\ra \Ph_\e\qu \text{in }W^{s,1}(\R^n)
\text{ and almost everywhere},\\
\|\Ph_j\|_{L^\infty(\R^n)}\le \|\Ph_\e\|_{L^\infty(\R^n)}.
\end{align*}
It follows from \eqref{eq:graph-bound} and the linearity in the test function that $\lan H_s[u],\Ph_j\ran\ra \lan H_s[u],\Ph_\e\ran$. Moreover, we have
\begin{align*}
0\le u^q\Ph_j\le \|\Ph_\e\|_{L^\infty(\R^n)}u^q\mathbf1_D
\in L^1(\R^n).
\end{align*}
Applying the dominated convergence theorem to the right-hand side of \eqref{eq:weak-mean-curvature} with $\vp=\Ph_j$ and letting $j\ra \infty$, we obtain the desired inequality for $\Ph_\e$ (see also \cite{Kim26} for weak solutions).

We next associate a symmetric kernel with the given function $u$ (cf. \cite{Fall20}).
Let $A_s(t)=\int_0^1g_s(\theta t)\,d\theta$. Observe that $G_s(t)=tA_s(t)$, $A_s$ is even, and $0<A_s\le 1$.
For $x\ne y$, we define
\begin{align*}
K_u(x,y):=
\fr{A_s\left(\dfrac{u(x)-u(y)}{|x-y|}\right)}{|x-y|^{n+1+s}},
\end{align*}
and let $K_u=0$ on the diagonal.
Since $A_s$ is even and $0<A_s\le 1$, it follows that $K_u$ satisfies \Cref{ass:kernel} with $p=2$, order $\bar s=(1+s)/2$, and $\La=1$.
For $x\ne y$, we use $G_s(t)=tA_s(t)$ to obtain $G_s(\de u/|x-y|)/|x-y|^{n+s}=\de u\,K_u(x,y)$. Multiplying both sides by $\de v/2$ and integrating over $\R^{2n}$, we deduce
\begin{align*}
\lan H_s[u],v\ran=\fr{1}{2}\iint_{\R^{2n}}\de u\,\de v\,K_u(x,y)\,dy\,dx.
\end{align*}

Applying \eqref{eq:pointwise-cutoff} to $K_u$, we have $w_R\le CR^{-(1+s)}$.
Assume first that $0<q\le 1$. By the admissibility of the test functions, the argument concerning the zero set of $u$ in the proof of \Cref{lem:zero-set-decoupling} applies here. We can thus derive the estimate in \Cref{lem:inverse-iteration}.
Iterating this estimate as in the proof of \Cref{thm:picone-range}, we obtain $u=0$ almost everywhere.

It remains to consider the case $q>1$. Let $\vp_R$ be the cutoff function used in the proof of \Cref{thm:negative-range}.
By taking $(u+\e)^{-\al}\vp_R$ as a test function, we derive \eqref{eq:negative-caccioppoli} as in the proof of \Cref{prop:negative-caccioppoli}. Taking $\vp_R$ as a test function, we also obtain \eqref{eq:case3-plain-test}.
These two inequalities and the above estimate for the cutoff function suffice to carry out the proof of \Cref{thm:negative-range} including the critical case.
Since $2\bar s=1+s>1$ and $n/(n-2\bar s)=n/(n-1-s)$ for $n\ge 2$, this proves the assertion for the remaining exponents in \eqref{eq:graph-range}.
\end{proof}

We remark that \Cref{thm:nonlocal-mean-curvature} cannot be obtained directly from our previous result for $p=2$ in \cite{KL26}.
In that paper we assumed that the kernel was translation invariant. In the present case, even if we fix $h\ne 0$, the kernel $K_u(x,x+h)$ may depend on $x$ through the difference quotient $(u(x)-u(x+h))/|h|$.

For $n\ge 2$, the range of $q$ in \Cref{thm:nonlocal-mean-curvature} is sharp.
The following construction is similar to that of D'Ambrosio and Mitidieri \cite{DAmbrosioMitidieri10} for the local mean curvature operator.

\begin{proposition}\label{prop:graph-sharpness}
Suppose that $n\ge 2$, $0<s<1$, and $q>\fr{n}{n-1-s}$. Let
\begin{align*}
\be=\fr{1+s}{q-1} \qu \text{and} \qu f(x)=(1+|x|^2)^{-\be/2}.
\end{align*}
Then $u=af$ satisfies $H_s[u]\ge u^q$ in $\R^n$ both pointwise and in the weak sense for all sufficiently small $a>0$.
\end{proposition}

\begin{proof}
Since $G_s'(0)=1$, the linearization of $H_s$ at zero is a positive multiple of $(-\Delta)^{(1+s)/2}$.
We have chosen $\be$ so that $(-\Delta)^{(1+s)/2}|x|^{-\be}$ and $|x|^{-\be q}$ have the same degree of homogeneity, i.e., $\be+1+s=\be q$.
Note that $0<\be<n-1-s$ by the assumption on $q$.

Let $D_h f(x)=2f(x)-f(x+h)-f(x-h)$ and $t_\pm=a\fr{f(x)-f(x\pm h)}{|h|}$.
Writing $y=x+h$ in \eqref{eq:graph-mean-curvature} and pairing $h$ and $-h$, we have
\begin{align*}
H_s[af](x)=\fr{a}{2}\int_{\R^n}\fr{D_h f(x)}{|h|^{n+1+s}}\,dh
+\fr{1}{2}\int_{\R^n}\fr{G_s(t_+)+G_s(t_-)-(t_++t_-)}{|h|^{n+s}}\,dh.
\end{align*}
To estimate the linear term in $H_s[af]$ and the remainder, we first show that
\begin{align}\label{eq:graph-estimates}
\fr{1}{2}\int_{\R^n}\fr{D_h f(x)}{|h|^{n+1+s}}\,dh\ge cf(x)^q
\qu \text{and} \qu
\int_{\R^n}\fr{|D_h f(x)|}{|h|^{n+1+s}}\,dh\le Cf(x)^q
\end{align}
for some $c,C>0$ depending only on $n$, $s$, and $q$.

For a given $x\in \R^n$, let $\rho=\sqrt{1+|x|^2}$ and choose $e\in \bS^{n-1}$ such that $x=|x|e$.
For $z\ne \pm e$, let
\begin{align*}
F(t)=(1+|z|^2+2t\lan e,z\ran)^{-\be/2}+(1+|z|^2-2t\lan e,z\ran)^{-\be/2}.
\end{align*}
Since $F$ is even and convex on $[-1,1]$, it is nondecreasing on $[0,1]$. Hence
\begin{align*}
F(0)\le F\left(\fr{|x|}{\rho}\right)=\rho^\be\left(f(x+\rho z)+f(x-\rho z)\right)\le F(1),
\end{align*}
which gives
\begin{align*}
2-|e+z|^{-\be}-|e-z|^{-\be}
\le \rho^\be D_{\rho z}f(x)
\le 2-2(1+|z|^2)^{-\be/2}.
\end{align*}
Both bounds are $O(|z|^2)$ near the origin and bounded at infinity. Moreover, the singularities at $\pm e$ are integrable since $\be<n$.
Making the change of variables $h=\rho z$, we obtain
\begin{align*}
\int_{\R^n}\fr{|D_h f(x)|}{|h|^{n+1+s}}\,dh
\le C\rho^{-\be-1-s}=Cf(x)^q.
\end{align*}

For the first inequality in \eqref{eq:graph-estimates}, we use the lower bound to obtain
\begin{align*}
&\fr{1}{2}\int_{\R^n}\fr{D_h f(x)}{|h|^{n+1+s}}\,dh
=\fr{\rho^{-1-s}}{2}\int_{\R^n}\fr{D_{\rho z}f(x)}{|z|^{n+1+s}}\,dz
\ge \fr{\rho^{-\be-1-s}}{2}\int_{\R^n}\fr{2-|e+z|^{-\be}-|e-z|^{-\be}}{|z|^{n+1+s}}\,dz.
\end{align*}
By symmetry and the change of variables $y=e+z$, the right-hand side equals $cf(x)^q$ with
\begin{align*}
c&=\PV\int_{\R^n}\fr{1-|y|^{-\be}}{|e-y|^{n+1+s}}\,dy=\int_{B_1}\fr{(1-|y|^\be)(|y|^{1+s-n}-|y|^{-\be})}{|e-y|^{n+1+s}}\,dy>0,
\end{align*}
where the second equality follows from the change of variables $y\mapsto \fr{y}{|y|^2}$ outside $B_1$.
Since $|e|=1$, we have $\left|e-\fr{y}{|y|^2}\right|=\fr{|e-y|}{|y|}$. Thus, for any $\e>0$,
\begin{align*}
\int_{\substack{|y|>1\\ |e-y|>\e}}\fr{1-|y|^{-\be}}{|e-y|^{n+1+s}}\,dy
=\int_{\substack{|y|<1\\ |e-y|>\e|y|}}\fr{(1-|y|^\be)|y|^{1+s-n}}{|e-y|^{n+1+s}}\,dy.
\end{align*}
Replacing $\e|y|$ by $\e$ gives an error of at most $C\e^{1-s}$ since the omitted region is contained in $\{\fr{\e}{1+\e}<|e-y|\le \e\}$ and the transformed integrand is bounded by $C\e^{-n-s}$ there.
The positivity of $c$ follows from $\be<n-1-s$. By rotational symmetry, $c$ is independent of $e$.

We now estimate the remainder.
Since $G_s$ is odd, we have
\begin{align*}
|G_s(t_+)+G_s(t_-)-(t_++t_-)|&=\left|\int_{-t_-}^{t_+}(g_s(t)-1)\,dt\right|\\
&\le Ca^2|t_++t_-|=Ca^3\fr{|D_h f(x)|}{|h|},
\end{align*}
where we used $|g_s(t)-1|\le Ct^2$ and $|t_\pm|\le a\|\D f\|_{L^\infty(\R^n)}$.
Combining this estimate with \eqref{eq:graph-estimates}, we obtain by symmetry
\begin{align*}
H_s[u](x)&=\fr{1}{2}\int_{\R^n}\fr{G_s(t_+)+G_s(t_-)}{|h|^{n+s}}\,dh\\
&\ge a(c-Ca^2)f(x)^q.
\end{align*}
Since $q>1$, we can take $a>0$ sufficiently small so that $Ca^2+a^{q-1}\le c$.
Then $H_s[u]\ge a^q f^q=u^q$ in $\R^n$.

Finally, since $|G_s(t_+)+G_s(t_-)|\le |t_++t_-|$, it follows from \eqref{eq:graph-estimates} that the integral in \eqref{eq:graph-mean-curvature} over $|x-y|>\e$ is bounded in absolute value by $Caf(x)^q$.
For any nonnegative $\vp\in C_c^\infty(\R^n)$, we multiply this integral by $\vp(x)$ and integrate in $x$.
By symmetry, we may replace $\vp(x)$ by $\fr{\vp(x)-\vp(y)}{2}$ in the double integral.
Letting $\e\ra 0$, we obtain from \eqref{eq:graph-bound} and the dominated convergence theorem that
\begin{align*}
\lan H_s[u],\vp\ran=\int_{\R^n}H_s[u]\vp\,dx\ge \int_{\R^n}u^q\vp\,dx.
\end{align*}
\end{proof}

\section*{Statements and Declarations}

\noindent\textbf{Funding.}
Taehun Lee is supported by a National Research Foundation of Korea (NRF) grant funded by the Korean government (MSIT) (Grant No.~\mbox{RS-2023-00211258}).
Takwon Kim is supported by a National Research Foundation of Korea (NRF) grant funded by the Korean government (MSIT) (Grant No.~\mbox{RS-2024-00351151}).

\smallskip
\noindent\textbf{Competing interests.}
The authors declare that they have no competing interests.

\smallskip
\noindent\textbf{Data availability.}
No datasets were generated or analyzed in this study.

\smallskip
\noindent\textbf{Use of generative AI.}
The authors used OpenAI Codex to help develop and check some of the arguments and to improve the exposition.
The authors take full responsibility for the content of the paper.


\begin{thebibliography}{99}

\bibitem{BirindelliDuGalise25}
I.~Birindelli, L.~Du, and G.~Galise,
\newblock Liouville results for semilinear integral equations with conical diffusion,
\newblock Calc. Var. Partial Differential Equations \textbf{64} (2025), Paper No.~86.

\bibitem{BiswasQuaas26}
R.~Biswas and A.~Quaas,
\newblock Fundamental solutions of the fractional $p$-Laplacian in
cone-like domains, with applications to Liouville-type theorems
and global H\"older regularity,
\newblock arXiv:2611.07157v2 (2026).

\bibitem{BrascoFranzina14}
L.~Brasco and G.~Franzina,
\newblock Convexity properties of Dirichlet integrals and Picone-type
inequalities,
\newblock Kodai Math. J. \textbf{37} (2014), no.~3, 769--799.

\bibitem{CabreCozzi19}
X.~Cabr\'e and M.~Cozzi,
\newblock A gradient estimate for nonlocal minimal graphs,
\newblock Duke Math. J. \textbf{168} (2019), no.~5, 775--848.

\bibitem{CaffarelliRoquejoffreSavin10}
L.~Caffarelli, J.-M.~Roquejoffre, and O.~Savin,
\newblock Nonlocal minimal surfaces,
\newblock Comm. Pure Appl. Math. \textbf{63} (2010), no.~9, 1111--1144.

\bibitem{CozziFarinaLombardini21}
M.~Cozzi, A.~Farina, and L.~Lombardini,
\newblock Bernstein-Moser-type results for nonlocal minimal graphs,
\newblock Comm. Anal. Geom. \textbf{29} (2021), no.~4, 761--777.

\bibitem{CozziLombardini21}
M.~Cozzi and L.~Lombardini,
\newblock On nonlocal minimal graphs,
\newblock Calc. Var. Partial Differential Equations \textbf{60} (2021), no.~4, Paper No.~136.

\bibitem{DAmbrosioMitidieri10}
L.~D'Ambrosio and E.~Mitidieri,
\newblock A priori estimates, positivity results, and nonexistence theorems for quasilinear degenerate elliptic inequalities,
\newblock Adv. Math. \textbf{224} (2010), no.~3, 967--1020.

\bibitem{DelPezzoPichuchoQuaas26}
L.~M. Del Pezzo, B.~Pichucho, and A.~Quaas,
\newblock The Serrin exponent for Lane--Emden inequalities driven by sums of fractional $p$-Laplacians,
\newblock arXiv:2610.30415v1 (2026).

\bibitem{DelPezzoQuaas26}
L.~M. Del Pezzo and A.~Quaas,
\newblock The fundamental solution of the fractional $p$-laplacian,
\newblock NoDEA Nonlinear Differential Equations Appl. \textbf{33} (2026), Paper No.~62.

\bibitem{DiCastroKuusiPalatucci14}
A.~Di Castro, T.~Kuusi, and G.~Palatucci,
\newblock Nonlocal Harnack inequalities,
\newblock J. Funct. Anal. \textbf{267} (2014), no.~6, 1807--1836.

\bibitem{DiNezzaPalatucciValdinoci12}
E.~Di Nezza, G.~Palatucci, and E.~Valdinoci,
\newblock Hitchhiker's guide to the fractional Sobolev spaces,
\newblock Bull. Sci. Math. \textbf{136} (2012), no.~5, 521--573.

\bibitem{Fall20}
M.~M. Fall,
\newblock Regularity results for nonlocal equations and applications,
\newblock Calc. Var. Partial Differential Equations \textbf{59} (2020), no.~5, Paper No.~181.

\bibitem{FazlySire19}
M.~Fazly and Y.~Sire,
\newblock Symmetry properties for solutions of nonlocal equations involving nonlinear operators,
\newblock Ann. Inst. H. Poincar\'e Anal. Non Lin\'eaire \textbf{36} (2019), no.~2, 523--543.

\bibitem{FelmerQuaas11}
P.~Felmer and A.~Quaas,
\newblock Fundamental solutions and Liouville type theorems for nonlinear integral operators,
\newblock Adv. Math. \textbf{226} (2011), no.~3, 2712--2738.

\bibitem{JarohsWeth19}
S.~Jarohs and T.~Weth,
\newblock On the strong maximum principle for nonlocal operators,
\newblock Math. Z. \textbf{293} (2019), no.~1--2, 81--111.

\bibitem{JleliSamet26}
M.~Jleli and B.~Samet,
\newblock Sharp integral Liouville dichotomy for fractional semilinear inequalities,
\newblock arXiv:2612.14639v1 (2026).

\bibitem{Kim26}
M.~Kim,
\newblock Removable singularities for nonlocal minimal graphs,
\newblock J. Geom. Anal. \textbf{36} (2026), no.~3, Paper No.~96.

\bibitem{KL26}
T.~Kim and T.~Lee,
\newblock Liouville theorems for nonlocal Lane--Emden inequalities
with degenerate kernels,
\newblock arXiv:2602.13822v2 (2026).

\bibitem{Liu25_arxiv}
L.~Liu,
\newblock Nontrivial nonnegative weak solutions to fractional
$p$-Laplace inequalities,
\newblock arXiv:2501.11989v2 (2025).

\bibitem{MitidieriPohozaev01}
E.~Mitidieri and S.~I. Pokhozhaev,
\newblock \emph{A priori estimates and the absence of solutions of
nonlinear partial differential equations and inequalities},
\newblock Proc. Steklov Inst. Math. \textbf{234} (2001), no.~3,
1--362.

\bibitem{SerrinZou02}
J.~Serrin and H.~Zou,
\newblock Cauchy--Liouville and universal boundedness theorems for
quasilinear elliptic equations and inequalities,
\newblock Acta Math. \textbf{189} (2002), no.~1, 79--142.

\bibitem{WangXiao16}
Y.~Wang and J.~Xiao,
\newblock A uniqueness principle for $u^p\le(-\Delta)^{\alpha/2}u$ in the Euclidean space,
\newblock Commun. Contemp. Math. \textbf{18} (2016), no.~6, 1650019, 17 pp.

\bibitem{WangXie26}
Z.~Wang and J.~Xie,
\newblock A Liouville theorem for the subcritical Lane--Emden equation with the fractional $p$-Laplacian,
\newblock arXiv:2612.19813v1 (2026).

\end{thebibliography}
\end{document}